\documentclass[11pt,a4paper]{article}
\usepackage[T1]{fontenc}
\usepackage[utf8]{inputenc}
\usepackage{lmodern}
\usepackage{amsmath,amssymb,amsthm,mathrsfs}
\usepackage{mathtools}
\usepackage[margin=1in]{geometry}
\usepackage{microtype}
\usepackage{parskip}
\usepackage{needspace}
\usepackage{xcolor}
\usepackage{enumitem}
\usepackage[hidelinks,bookmarksnumbered=true]{hyperref}

\hypersetup{
  pdftitle={A two-page proof of the Szemer\'edi--Trotter theorem in $\mathbb F^2$},
  pdfauthor={Thang Pham, Chun-Yen Shen, Dung The Tran, and Boqing Xue},
  pdfsubject={Point--line incidences in the plane},
  pdfkeywords={Szemer\'edi--Trotter theorem, finite fields, polynomial partitioning, Wronskians}
}

\newcommand{\ST}{Szemer\'edi--Trotter}
\newcommand{\FF}{\mathbb{F}}
\newcommand{\LL}{\mathcal{L}}
\newcommand{\PP}{\mathcal{P}}
\newcommand{\RR}{\mathbb{R}}
\newtheorem{theorem}{Theorem}[section]
\theoremstyle{remark}

\numberwithin{equation}{section}
\title{A two-page proof of the Szemer\'{e}di--Trotter theorem in $\mathbb{F}^2$}

\author{%
  Thang Pham\thanks{Institute of Mathematics and Interdisciplinary Sciences,
    Xidian University. \newline
\hspace*{0.45cm} Email: \texttt{thangphammath@xidian.edu.cn}.}%
\and Chun-Yen Shen\thanks{National Taiwan University. ~Email: \texttt{cyshen@math.ntu.edu.tw.}}
  \and Dung The Tran\thanks{VNU University of Science, Hanoi, Vietnam. ~Email: \texttt{tranthedung56@gmail.com.}}
  \and Boqing Xue\thanks{Institute of Mathematical Sciences,
    ShanghaiTech University. Email: \texttt{xuebq@shanghaitech.edu.cn}.}%
}

\date{}

\begin{document}

\maketitle

\begin{abstract}
We give a self-contained two-page proof of the Szemer\'{e}di--Trotter theorem over arbitrary fields. Let $\PP$ be a set of $m$ points and $\LL$ a set of $n$ distinct affine lines in $\FF^2$. When $\FF$ has characteristic $p>0$, we prove that
\[
 I(\PP,\LL)\lesssim m+n+(mn)^{2/3}+\frac{mn}{p}.
\]
The same bound holds without the last term when $\FF$ has characteristic zero. We use an algebraic substitute for polynomial partitioning. The key step is to count zeros of a Wronskian on a single line.
\end{abstract}

\section{Introduction}\label{sec:intro}

Let $\PP$ be a set of $m$ points and $\LL$ a set of $n$ distinct affine lines in the plane over a field $\FF$. Write
\[
 I(\PP,\LL):=\bigl|\{(u,\ell)\in\PP\times\LL:u\in\ell\}\bigr|.
\]
Over $\RR$, the \ST{} theorem \cite{ST} gives
\[
 I(\PP,\LL)\lesssim (mn)^{2/3}+m+n,
\]
where the implied constant is absolute. This estimate is sharp up to a constant factor. For instance, the $N^3$ lines $y=ax+b$ with integers $1\le a\le N$ and $1\le b\le N^2$ each contain $N$ points of the integer grid $\{1,\ldots,N\}\times\{1,\ldots,2N^2\}$. A single line containing all the points and a pencil of lines through a single point account for the two linear terms.

In positive characteristic, an additional term is necessary. For $q=p^r$, the $p^2$ points of $\FF_p^2\subseteq\FF_q^2$ and the $p^2$ lines $y=ax+b$ with $a,b\in\FF_p$ determine $p^3$ incidences. Taking $q=p^2$ shows that a term $mn/q$ would not suffice. Lewko~\cite{Lewko} and, independently, Miao and Xie~\cite{MX} proved the \ST{} estimate over prime fields with the additional term $mn/p$. Lewko proved the estimate over every field of characteristic $p$ and obtained the classical bound in characteristic zero. For a comparison of the two proofs, see \cite[\S1.1]{Yu}.

Kaplan, Matou\v{s}ek, and Sharir \cite[\S3]{KMS} gave a short proof of the real \ST{} theorem using polynomial partitioning. Removing the zero set of a polynomial of degree $D$ from a real line leaves at most $D+1$ intervals, each in a single connected component of the complement in the plane. In three dimensions, Koll\'ar~\cite[paragraph~7]{Kollar}
noted that it was unclear what could replace the polynomial
ham sandwich step in the Guth--Katz argument~\cite{GK}
over $\mathbb C$ or finite fields.

In our work on distances \cite[Theorem~1.4 and Corollary~1.5]{PSTX}, we developed an algebraic substitute for this step in the proof of the three-dimensional rich-point theorem. We used a polynomial to decompose the incidences into planar configurations and then applied the point--line incidence theorem in each plane.

It is natural to ask whether the same method can prove the planar theorem itself. Here we give a short elementary proof of the following result. This paper begins a planned series on algebraic substitutes for polynomial partitioning over arbitrary fields.

\begin{theorem}\label{thm:main}
Let $\PP$ be a set of $m$ points and $\LL$ a set of $n$ distinct affine lines in $\FF^2$. If $\FF$ has characteristic $p>0$, then
\[
 I(\PP,\LL)\lesssim m+n+(mn)^{2/3}+\frac{mn}{p}.
\]
If $\FF$ has characteristic zero, then
\[
 I(\PP,\LL)\lesssim m+n+(mn)^{2/3}.
\]
The implied constants are absolute.
\end{theorem}

Our proof is self-contained. It uses only basic linear algebra and elementary properties of fields and polynomials.

Bourgain, Katz, and Tao~\cite{BKT} proved the first nontrivial point--line incidence bound over $\FF_p$. For small sets, Helfgott and Rudnev~\cite{HR} obtained an explicit exponent, later improved by Jones~\cite{Jones1,Jones2} and by Stevens and de Zeeuw~\cite{SdZ}. Vinh's spectral estimate~\cite{Vinh} is particularly effective for large sets. More recently, Lund, Pham, and Vinh~\cite{LPV} obtained a sharper bound for lines in few directions. A point--curve analogue over prime fields is due to Le Quang-Ham~\cite{QuangHam}. T\'oth~\cite{Toth} extended the \ST{} theorem to $\mathbb C^2$, and Zahl~\cite{Zahl} gave another proof using polynomial partitioning.

\paragraph{The idea of the proof.} In the real plane, the degree of the partitioning polynomial controls the number of cells that each line can meet. Here the degree of an interpolating polynomial controls a sum of multiplicities along a single line. We first remove points on too few lines and lines with too few points. If any incidence remains, every remaining line contains many points, each of which lies on many lines. It therefore
suffices to bound the number of such points on just one of these lines.

As in Lewko~\cite[(9)]{Lewko} and Miao and
Xie~\cite[\S2]{MX}, we lift each line $y=ax+b$
to the line parametrized by $(t,at+b,a)$.
Following Lewko~\cite[(10)--(11)]{Lewko}, we construct
a nonzero polynomial $P(x,y,z)$ with suitable degree
bounds that vanishes identically on every lifted line.

The difficulty is that we cannot count the zeros of $P$ on any of these lines, since its restriction is identically zero. We overcome this difficulty by choosing $P$ of least possible degree in $y$. This allows us to find a line $\ell:y=ax+b$ on whose lift $P_y$ does not vanish identically.

Following an idea from~\cite{PSTX}, we vary the slope of $\ell$ while keeping a point $(s,y_0)$ on $\ell$ fixed. The key observation is that if this point lies on many input lines, then
$
 P(t,y_0+\alpha(t-s),\alpha)
$
vanishes to high order at $t=s$ for every $\alpha$. In particular, this property is preserved under differentiation with respect to $\alpha$. Setting $\alpha=a$ after differentiation gives a polynomial of the form
$
 A(t)-sB(t),
$
where $A$ and $B$ are independent of the choice of the point and $B\neq 0$.

The remaining difficulty is that we have a different polynomial for each point on $\ell$. We resolve this by observing that
$
 (A-sB)'B-(A-sB)B'=A'B-AB'.
$
Thus, a single Wronskian captures the zeros arising from all these points, with a loss of at most one in each multiplicity. If the Wronskian vanishes identically, a simpler argument using $B$ suffices.

\clearpage
\section{Proof of Theorem~\ref{thm:main}}\label{sec:proof}

We may assume $m,n\geq 1$. Put $X=(mn)^{1/3}$ in characteristic zero and
$X=\min\{(mn)^{1/3},p\}$ in characteristic $p$. In either case, $X^3\leq mn$.

Repeatedly remove any point incident to at most $1+3n/X$ of the remaining lines or any line containing at most $1+2m/X$ of the remaining points. The number of incidences removed is at most
\[
 m\left(1+\frac{3n}{X}\right)+n\left(1+\frac{2m}{X}\right)=m+n+\frac{5mn}{X}.
\]
Since $mn/X=(mn)^{2/3}$ in characteristic zero and
$mn/X=\max\{(mn)^{2/3},mn/p\}$ in characteristic $p$,
it suffices to show that no incidence remains.

Suppose otherwise. Write $\PP'$ and $\LL'$ for the remaining sets. Every point of $\PP'$ lies on more than $1+3n/X$ lines of $\LL'$, and every line of $\LL'$ contains more than $1+2m/X$ points of $\PP'$. Working over $K=\FF(\xi)$, the field of rational functions in an indeterminate $\xi$ over $\FF$, we consider the invertible linear change of coordinates $(x,y)\mapsto (x+\xi y,y)$. For every nonzero direction vector $(v_1,v_2)\in\FF^2$, the corresponding direction vector in the new coordinates is $(v_1+\xi v_2,v_2)$. Since $\xi$ is an indeterminate, we have $v_1+\xi v_2\neq 0$ in $K$. Note that passing from $\FF$ to $K$ and applying this change of coordinates preserve all incidences, and that $K$ has the same characteristic as $\FF$. Thus, we may assume that no line of $\LL'$ is vertical.

Put
\[
 d=\lceil X\rceil-1,\qquad e=\left\lfloor\frac{2n}{X}\right\rfloor.
\]
We seek a nonzero polynomial $P\in K[x,y,z]$ with $\deg_{x,y}P\leq d$ and $\deg_zP\leq e$ such that
\begin{equation}\label{eq:lift}
P(t,at+b,a)=0 \quad\text{in } K[t]
\qquad\text{for every line }\,y=ax+b\text{ in }\LL'.
\end{equation}
Here $\deg_{x,y}$ denotes the total degree in $x,y$. The left-hand side of \eqref{eq:lift} has degree at most $d$ in $t$, so each line imposes at most $d+1$ homogeneous linear conditions on the coefficients of $P$. Since $d+2>X$ and $e+1>2n/X$,
the number of coefficients satisfies
\[
 (e+1)\binom{d+2}{2}>n(d+1).
\]
Thus, such a polynomial exists. Among all such nonzero polynomials, choose $P$ of least degree in $y$.

If $P$ were independent of $y$, then by \eqref{eq:lift} each coefficient of $P$ in powers of $x$ would be a
polynomial in $z$ of degree at most $e$ vanishing at every slope of a line in $\LL'$. Since the lines through
any point of $\PP'$ give at least $1+3n/X> e$ distinct slopes, this would imply $P=0$, a contradiction. Thus, $P$ depends on $y$. Since $d<X\leq p$ in positive
characteristic, we have $P_y\neq 0$. By the minimality of
$\deg_y P$, there is a line $\ell:y=ax+b$ in $\LL'$ such
that $P_y(t,at+b,a)\neq 0$ in $K[t]$.

Fix this line and put
\[
 B(t)=P_y(t,at+b,a),\qquad A(t)=tB(t)+P_z(t,at+b,a).
\]
By construction $B\neq 0$. Since $\deg_{x,y}P_y\leq d-1$, we have $\deg B\leq d-1$ and $\deg A\leq d$.

Let $u=(s,y_0)\in\PP'\cap\ell$, and let $r_u$ be the number of lines of $\LL'$ through $u$. The line of slope
$\alpha$ through $u$ has equation $y=y_0+\alpha(x-s)$ and coincides with $\ell$ when $\alpha=a$. Treating $\alpha$ as an indeterminate, write
\[
 P(t,y_0+\alpha(t-s),\alpha)=\sum_{j=0}^d g_j(\alpha)(t-s)^j.
\]
Each factor of $\alpha$ coming from the second variable is accompanied by a factor of $t-s$. Hence, $\deg g_j\leq e+j$. By \eqref{eq:lift}, each $g_j$ vanishes at the $r_u$ distinct slopes of the lines through $u$. Thus, $g_j=0$ in $K[\alpha]$ for $j<r_u-e$, and hence
\[
 (t-s)^{r_u-e}\mid P(t,y_0+\alpha(t-s),\alpha)  \qquad\text{in }K[t,\alpha].
\]
The factor on the left is independent of $\alpha$. Differentiating with respect to $\alpha$ and setting $\alpha=a$ therefore gives
\[
 \left.\frac{\partial}{\partial\alpha}  P(t,y_0+\alpha(t-s),\alpha)\right|_{\alpha=a}  =(t-s)B(t)+P_z(t,at+b,a)=A(t)-sB(t).
\]
It follows that
\begin{equation}\label{eq:variation}
 (t-s)^{r_u-e}\mid A(t)-sB(t).
\end{equation}
As $u$ varies, the polynomial $A-sB$ changes. We count these zeros using a single polynomial.

Suppose first that $A$ and $B$ are linearly independent over $K$. Their Wronskian $W=A'B-AB'$ is nonzero. Indeed, a change of basis multiplies $W$ by a nonzero scalar. By cancelling leading terms if necessary, we may choose a basis of degrees $i>j$ with leading coefficients $c_i,c_j$, respectively. The coefficient of $t^{i+j-1}$ in the new Wronskian is $(i-j)c_ic_j$, which is nonzero since $0<i-j\leq d$ and $d<p$ in positive characteristic.

For every $u=(s,y_0)\in\PP'\cap\ell$, the identity
\[
 W=(A-sB)'B-(A-sB)B'
\]
and \eqref{eq:variation} give a zero of $W$ at $s$ of order at least $r_u-e-1$. Since $r_u>1+3n/X$ and $e\leq 2n/X$, this order is greater than $n/X$. Also note that distinct points of $\ell$ have distinct first coordinates $s$. Consequently,
\[
 2d\geq\deg W>\frac{2m}{X}\cdot\frac{n}{X}=\frac{2mn}{X^2}\geq 2X,
\]
contrary to $d<X$.

If $A,B$ are linearly dependent, then $A-sB$ is a nonzero multiple of $B$ for all but at most one value of $s$. Even after omitting that point, more than $2m/X$ points remain on $\ell$. For each remaining point $u=(s,y_0)$, one has $(t-s)^{r_u-e}\mid B(t)$ by \eqref{eq:variation}. Summing the multiplicities yields $\deg B>2X$, again a
contradiction. Thus, the deletion process removes every incidence. This completes the proof of Theorem~\ref{thm:main}.\hfill$\square$

\end{document}